\documentclass[preprint,12pt]{amsart}
\usepackage{anyfontsize}

\AtBeginDocument{
    \fontsize{12}{14}\selectfont
}

\usepackage[margin=1in]{geometry}

\usepackage{amsmath}
\usepackage{amsfonts}
\usepackage{amssymb}
\usepackage{amsthm}
\usepackage{mathtools}
\usepackage{esint}
\usepackage[initials, short-journals]{amsrefs}
\usepackage{mathrsfs}
\usepackage[mathcal]{eucal}

\usepackage{enumerate}
\usepackage[shortlabels]{enumitem}
\usepackage{verbatim}
\usepackage{setspace}

\usepackage{graphicx}
\usepackage[dvipsnames]{xcolor}

\usepackage{tikz-cd}
\usepackage{subcaption}
\usepackage{pgfplots}
\pgfplotsset{compat=1.18}

\usepackage[
    colorlinks=true,
    linkcolor=blue,
    citecolor=green
]{hyperref}

\usepackage[nameinlink,capitalise]{cleveref}
\hypersetup{pdftitle={Nonlinear stability of the Guderley imploding shock wave in radial symmetry}, pdfauthor={Giorgio Cialdea}}

\newcommand{\bbR}{\mathbb{R}}

\renewcommand{\phi}{\varphi}

\newcommand{\R}{\mathbb{R}}

\newcommand{\rn}{\mathbb{R}^n}
\newcommand{\sn}{S^{n-1}}

\newcommand{\psum}{{+_{\negthinspace\kern-2pt p}}\,}
\newcommand{\dpsum}{{\tilde+_{\negthinspace\kern-1pt p}}\,}

\newcommand{\lsub}[1]{
    \hskip -1.5pt
    \lower.5ex\hbox{$_{#1}$}
}

\newcommand{\cK}{\mathcal{K}}

\newcommand{\cH}{\mathcal{H}}

\newcommand{\eps}{\epsilon}

\newtheorem{theorem}{Theorem}[section]

\newtheorem{lemma}[theorem]{Lemma}

\theoremstyle{definition}

\newtheorem*{definition*}{Definition}

\begin{document}

\title{The weighted logarithmic Minkowski problem}
\author{Lily Liu}

\address{Courant Institute, Department of Mathematics, New York University, New York, NY 10012.}


\begin{abstract}
    The Orlicz Minkowski problem generalizes the $L_p$ Minkowski problem from the $L_p$ to the Orlicz setting. Much of its study has focused on the case corresponding to $p\ge 1$. The Orlicz Minkowski problem corresponding to the critical case of $p=0$, the logarithmic Minkowski problem, has not yet been appropriately formulated due to the complications arising from the subspace concentration of the cone-volume measure.    
    In this paper, we introduce the weighted cone-volume measure and provide sufficiency results for the corresponding weighted logarithmic Minkowski problem. The weighted cone-volume measure exhibits a looser concentration condition than the cone-volume measure, so a greater class of measures can be seen as the weighted cone-volume measure of a convex body. 
\end{abstract}

\maketitle

\section{Introduction}

Minkowski problems are an important class of questions in convex geometry that have a long history.
These problems aim to characterize geometric measures, such as the surface area measure in the classical Brunn-Minkowski theory and the family of $L_p$ surface area measures in the $L_p$ Brunn-Minkowski theory. For comprehensive descriptions of Minkowski problems, refer to \cite{HYZ25bulletin}.
The singular case of the family of $L_p$ surface area measures is the $p=0$ case, which corresponds to the cone-volume measure and is associated with the logarithmic Minkowski problem. It is shown in an upcoming paper that the cone-volume measure is the only case among the family of $L_p$ surface area measures that has the subspace measure concentration property \cite{Liu26}. This makes the logarithmic Minkowski problem more intricate to solve. This paper introduces the weighted cone-volume measure and studies the weighted logarithmic Minkowski problem.

The $L_p$ Minkowski problem was posed by Lutwak in \cite{L93jdg} for the $L_p$ surface area measure, defined as 
\begin{equation}\label{e:lp-surface-area}
    S_K^{(p)}(\omega) = \int_{x\in\nu_K^{-1}(\omega)}
    (x\cdot \nu_K(x))^{1-p} \, d\mathcal H^{n-1}(x),
\end{equation}
for a convex body $K \subset\bbR^n$ with the origin in its interior and any Borel set $\omega \subset S^{n-1}$. We use $\nu_K$ to refer to its Gauss map, and $\mathcal H^{n-1}$ is the $(n-1)$-dimensional Hausdorff measure. These are explained further in the preliminaries, Section \ref{sec:prelim}.
The support function $h_K$ is also detailed further in Section \ref{sec:prelim}, where we see that 
$h_K(\nu_K(x)) = x\cdot \nu_K(x)$ for almost every $x$. Then $S_K^{(1)}$ is the surface area measure $S_K$, and it is clear that 
\begin{align*}
    dS_K^{(p)} = h_K^{1-p}dS_K.
\end{align*}
The following $L_p$ Minkowski problem is a key problem, which involves prescribing the $L_p$ surface area measure.

\vskip 6pt
\noindent
\textbf{$L_p$-Minkowski problem:} For a finite Borel measure $\mu$ on the unit sphere $S^{n-1}$, find necessary and sufficient conditions on $\mu$ so that
\begin{align*}
    S_K^{(p)} = \mu
\end{align*}
for a convex body $K$ in $\bbR^n$.

When $\mu$ has a density $f$, the associated Monge-Amp\`ere equation is
\begin{align*}
    \det(\nabla_{ij}h + h\delta_{ij}) = \frac{f}{h^{1-p}},
\end{align*}
where $h_{ij}$ is the covariant derivative of $h$ with respect to an orthonormal frame in $\sn$ and $\delta_{ij}$ is the Kronecker delta.
The $L_p$ Minkowski problem has been studied from many perspectives
\cites{L93jdg, HLYZ10, LYZ04tams, CW06, HLYZ05dcg, CLZ17, BBCY, Zhu4, BIS19}. 

As discussed above, the singular case of the $L_p$ Minkowski problem is the $p=0$ case, which corresponds to the logarithmic Minkowski problem, where the cone-volume measure is prescribed, with $V_K = \frac1n S_K^{(0)}$.

\vskip 6pt
\noindent
\textbf{Logarithmic Minkowski problem:} For a finite Borel measure $\mu$ on the unit sphere $S^{n-1}$, find necessary and sufficient conditions on $\mu$ so that
\begin{align*}
    V_K = \mu
\end{align*}
for a convex body $K$ in $\bbR^n$.

This problem has been studied from many perspectives, such as discrete, even, or smooth measures \cites{GL94, St02, St03, CW06, BLYZ13jams, HLL, HSW, X1, HL14, BH16, CDS15I, CDS15II, CDS15III, HNS19, Zhu14, BHZ16, CLZ19}. 
The logarithmic Minkowski problem is also a special case of the dual Minkowski problem for the singular case $j=n$. For solutions to dual Minkowski problems, refer to \cites{HLYZ16acta, Zhao18, BHP18, BLYZZ19adv, HLYZ18jdg, Zhao17}.

In 2013, the logarithmic Minkowski problem for even measures in any dimension was solved by B\"or\"oczky-Lutwak-Yang-Zhang \cite{BLYZ13jams}. In particular, they showed a necessary and sufficient condition for existence, called the subspace concentration condition:

For any proper $i$-dimensional linear subspace $\xi_i$, the even cone-volume measure cannot be too concentrated on this subspace, so we have 
\begin{equation}\label{e:properdef0}
 \frac{V_K(\xi_i\cap S^{n-1})}{V_K(S^{n-1})}\leq \frac{i}n,
\end{equation}
with more detailed restrictions in the equality case. The subspace concentration equality case is not considered in this paper. 

The logarithmic Minkowski problem is in fact characterized by the subspace concentration condition. This bound in measure concentration is the main difference between the logarithmic Minkowski problem and all other values for $p$. Indeed, it will be shown in \cite{Liu26} that for $p\neq 0$, the measure can concentrate fully on some lower-dimensional subspace $\xi$, with 
\begin{equation}
 \sup_{K\in \cK^n_o} \frac{S_K^{(p)}(\xi\cap S^{n-1})}{S_K^{(p)}(S^{n-1})} =1 .
\end{equation}
The logarithmic Minkowski problem has this critical difference between the smooth case, characterized by the Monge-Amp\`ere equation, and the nonsmooth measure equation, which requires a concentration condition, making this problem harder to solve.

Indeed, the non-symmetric case is still not fully solved for the logarithmic Minkowski problem. There have been works on non-symmetric polytopes  \cites{X1, HL14, BH16, Zhu14, BHZ16} and non-homogeneous measures \cites{Hu25pams, HXZ20, Liu22, FLX23}, and \cite{CLZ19} showed the sufficiency of the subspace concentration condition for non-even measures. Other works \cites{St02, St03, Saroglou15, BS24, KM18, BLYZ12adv, Hu25na, Hu25cvpde} address the uniqueness of the solution to the logarithmic Minkowski problem, which is also an active field of research.

Classical Brunn-Minkowski theory is generalized to $L_p$ Brunn-Minkowski theory via motivation from $L^p$ theory in analysis. This corresponds to the extension from the classical Minkowski problem to the $L_p$ Minkowski problem. In a similar way, $L_p$ Brunn-Minkowski theory is further extended to Orlicz Brunn-Minkowski theory, which motivated the parallel extension to the Orlicz Minkowski problem. This problem was first posed in 2010 by Haberl, Lutwak, Yang, and Zhang in ~\cite{haberl2010even}. 
They fix a continuous, decreasing function $\phi: (0,\infty) \to (0,\infty)$ and introduce the following problem.

\vskip 6pt
\noindent
\textbf{Orlicz Minkowski problem:} For a finite Borel measure $\mu$ on the unit sphere $S^{n-1}$, find necessary and sufficient conditions on $\mu$ so that 
\begin{align}\label{e:orlicz}
    c \phi(h_K) dS_K = d\mu.
\end{align}
for a convex body $K$ in $\bbR^n$ and some constant $c>0$.

In the symmetric case, the problem was solved in \cite{haberl2010even} for the constant $c = |K|^{-\alpha}$, with $1-\frac 1n < \alpha < 1$. 
This work generalizes the $L_p$-Minkowski problem in the spirit of the even $p>0$ case.  Similar solutions were obtained by Xie at the endpoint cases $\alpha = 1-\frac 1n$ \cite{Xie22PAMS} and $\alpha = 1$ \cite{Xie22AdvancesAM}, which still avoid $\phi$ preserving the subspace concentration condition.
Solutions were also found in other cases \cites{HH12, CW06, Li14, SL15, Sun18, SZ19, BBC19, JL19, WXL19, WXL20}.
Dual Orlicz Minkowski problems have also been studied \cites{ZXY18, XY20, LL20}. However, these existence proofs also did not consider the singular case corresponding to the logarithmic Minkowski problem.

Previous Orlicz Minkowski papers have required conditions on $\phi$ that eliminate the subspace concentration condition. The singular case $p=0$ corresponding to the logarithmic Minkowski problem has not yet been generalized in the Orlicz sense.

Thus, the Orlicz Minkowski problems generalize the $L_p$-Minkowski problems in the $p\neq 0$ case. To generalize the singular $p=0$ cone-volume case and preserve its subspace concentration properties, we define the \textit{weighted cone-volume measure} to be
\begin{align}\label{e:weighted}
    dV_K^{(\phi)} :=  \phi\left(\frac{h_{K}}{|K|^{1/n}}\right) dV_{K},
\end{align}
for $\phi:(0,\infty) \to (0,\infty)$ continuous, decreasing, and bounded away from 0 and $\infty$ and $|K|$ referring to the volume of $K$.

Let $\phi(0):= \lim\limits_{t\to0}\phi(t) <\infty $ and $\phi(\infty) := \lim\limits_{t\to\infty}\phi(t) >0$. Let the ratio $r_\phi := \frac{\phi(\infty)}{\phi(0)}$. Then define the weighted concentration constant to be 
\begin{align}\label{e:weighted-constant}
    b_i := \frac{i}{i+(n-i)r_\phi}.
\end{align}
It is shown in \cite{Liu26} that for origin-symmetric bodies 
\begin{align}\label{e:necessary}
    \frac{V_K^{(\phi)}(\xi_i \cap S^{n-1})}{V_K^{(\phi)}(S^{n-1})} \leq b_i < 1
\end{align}
and $b_i$ can be attained in the limit by a sequence of convex bodies, so this inequality is sharp.

The corresponding Minkowski problem addresses the singular $p=0$ case of the Orlicz Minkowski problem, with the above subspace concentration property that is similar to that of the logarithmic Minkowski problem.
\vskip 6pt
\noindent
\textbf{Weighted logarithmic Minkowski problem:} For a finite Borel measure $\mu$ on the unit sphere $S^{n-1}$, find necessary and sufficient conditions on $\mu$ and $\phi$ so that 
\begin{align}\label{e:weighted_meas}
    V_K^{(\phi)} = \mu
\end{align}
for a convex body $K$ in $\bbR^n$.

Note also that the argument of $\phi$ is invariant under rescalings of the convex body $K$. This allows us to circumvent some difficulties associated with the normalizing constant $c$ from the Orlicz Minkowski problem.

When $\mu$ has a density $f$, the associated Monge-Amp\`ere equation for the weighted logarithmic Minkowski problem is
\begin{align*}
    \det(\nabla_{ij}h + h\delta_{ij}) =  \frac{nf}{\phi\left(\frac{h}{|[h]|^{1/n}}\right)h},
\end{align*} 
where $[h]$ refers to the Wulff shape (or Aleksandrov body). This is the convex envelope of $h$ and is defined as 
\begin{align*}
    [h] = \{ x \in \bbR^n : x \cdot v \leq h(v)  \text{ for all } v\in S^{n-1}\}.
\end{align*}

\begin{theorem}\label{thm:Rsuff}
    Consider a continuous and decreasing function $\phi$ with $\infty > \phi(0)\geq \phi(t)\geq\phi(\infty) > 0$ for all $t$. 
    A non-zero finite even Borel measure $\mu$ on the unit sphere $\sn$ is the weighted cone-volume measure of an origin-symmetric convex body in $\rn$ if it satisfies the weighted subspace concentration condition:
    for any subspace $\xi_i$ with $0<\dim \xi_i = i < n$ 
    \begin{equation}\label{eqn:Rcond}
            \frac{\mu(\xi_i\cap S^{n-1})}{\mu(S^{n-1})}< \left(\frac{1+\sqrt{r_\phi}}{2}\right) b_i
    \end{equation}
\end{theorem}

Using the same proof as in \cite{BLYZ13jams}, we can also prove existence under the original sharp subspace concentration condition. 

\begin{theorem}\label{thm:in}
    Consider a continuous and decreasing function $\phi$ with $\infty > \phi(0)\geq \phi(t)\geq\phi(\infty) > 0$ for all $t$. A non-zero finite even Borel measure on the unit sphere $\sn$ is the weighted cone-volume measure of an origin-symmetric convex body in $\rn$ if it satisfies the strict classical subspace concentration condition: for any subspace $\xi_i$ with $0<\dim \xi_i = i < n$
    \begin{equation}\label{eqn:incond}
         \frac{\mu(\xi_i\cap S^{n-1})}{\mu(S^{n-1})} < \frac{i}n. 
    \end{equation}
\end{theorem}

In lower-dimensional subspaces, the assumption in Theorem \ref{thm:Rsuff} is weaker, and in higher-dimensional spaces, the assumption in Theorem \ref{thm:in} is weaker. Thus, Theorem \ref{thm:Rsuff} provides an existence theorem for a class of measures not included previously in the logarithmic Minkowski problem.

\section{Preliminaries}\label{sec:prelim}

For the setting of these questions, we consider a convex body $K$, which is a compact convex set with the origin in its interior. The set of convex bodies in $\R^n$ containing the origin in their interiors is denoted $\cK^n_o$. The set of convex bodies in $\R^n$ that are symmetric about the origin will be denoted $\cK^n_e$. The volume of $K$ will be denoted $|K|$, the $n$-dimensional Lebesgue measure of the set. The $k$-dimensional Hausdorff measure will be denoted $\cH^k$. The total measure of a finite Borel measure $\mu$ on $S^{n-1}$ will be denoted $|\mu| = \mu(S^{n-1})$.

The origin will be denoted $o$. We use $[x_1, \ldots, x_i]$ to denote the convex hull of the points $x_1,\ldots,x_i \in \R^n$.

The support function $h_K : \bbR^n \to \bbR$ of $K$ is defined to be 
\begin{align}
    h_K(x) = \max\{ x\cdot y : y \in K \}.
\end{align}
We can see that the support function is positively homogeneous of degree one, subadditive, and strictly positive and continuous on the unit sphere $\sn$.

The set $\cK^n_o$ will be viewed as equipped with the Hausdorff
metric. For a sequence $\{K_i\}$ of bodies in $\cK^n_o$
and a body $K\in \cK^n_o$, we say that
$\lim\limits_{i\to\infty}K_i=K$ if
\[
| h_{K_i}-h_{K} |_{\infty} \to0.
\]

To define the surface area measure, we first define the outer normal $u\in S^{n-1}$ of a boundary point $x\in \partial K$ to be any vector that satisfies $x\cdot u = h_K(u)$. Then the inverse spherical image of a Borel set $\omega \subset S^{n-1}$ is the set of all points of $\partial K$ with outer normal belonging to the set $\omega$. The preimage of the Gauss map $\nu^{-1}_K(\omega)$ may differ from the inverse spherical image by the exclusion of singular boundary points with more than one outer unit normal, but the set in this difference has $\cH^{n-1}$-measure zero. We will therefore refer to $\nu^{-1}_K(\omega)$ and the inverse spherical image interchangeably.

Then the surface area measure of a convex body $K \in \cK_o^n$ is a Borel measure $S_K$ on $S^{n-1}$ which gives the $\cH^{n-1}$-measure of the inverse spherical image of $\omega\subset S^{n-1}$, that is 
\begin{align*}
    S_K(\omega) = \cH^{n-1}(\nu^{-1}_K(\omega)).
\end{align*}
The volume of $K$ can be written 
\begin{align*}
    |K| = \frac 1n \int_{u\in S^{n-1}} h_K(u)dS_K(u).
\end{align*}
It is well known that the $L_p$ surface area measure $S_K^{(p)}$ is absolutely continuous with respect to the surface area measure $S_K$, and its Radon-Nikodym derivative is $h^{1-p}_K$, so we have
\begin{align}
    dS_K^{(p)}(\cdot) = h^{1-p}_K dS_K(\cdot).
\end{align}

Lastly, since we solve the desired measure equation by showing the existence of the corresponding convex body, we use the weak continuity of surface area measures. That is, if $\{K_i\}$ is a sequence of bodies in $\cK_o^n$, then 
\begin{equation}\label{weakconv}
\lim_{i\to\infty} K_i=K\in\cK^n_o\quad\Longrightarrow\quad
\lim_{i\to\infty} S_{K_i}=S_K,\,\,\textnormal{weakly}.
\end{equation}

For the variational formulation, we will need to introduce some notion of perturbation. We first define the Wulff shape (or Aleksandrov body) $K$ associated with a function $h\in C^+(S^{n-1})$ to be
\begin{align*}
    K=\  \bigcap_{u\in\sn}\{x\in\bbR^n:\,\,x\cdot u\leq h(u)\}
\end{align*}
Since $h$ is strictly positive and continuous, its Wulff shape $K$ is an element of $\cK_o^n$. This Wulff shape can equivalently be defined as the unique maximal element with respect to set inclusion, that is, 
\begin{align*}
    K = \max\{Q\in\cK_o^n : h_Q \leq h\}.
\end{align*}
Thus we clearly have that for the Wulff shape $K$ associated with $h$, 
\begin{align*}
    h_K \leq h,
\end{align*}
and in fact, 
\begin{equation}\label{wulfft}
h_{K}= h,\qquad\textnormal{a.e. with respect to} \,\,S_{K}.
\end{equation}
If $h$ is already the support function of a convex body $K \in \cK_o^n$, then $K$ itself is the Wulff shape associated with $h$. If $h$ is an even function, then the Wulff shape associated with $h$ is therefore origin-symmetric.

In order to use Aleksandrov's Lemma in the next section, we now establish the continuity of $|[h]|$, the volume of the Wulff shape associated with $h$. Aleksandrov's convergence lemma (see, e.g., \cite{Sch93}*{Lemma 6.5.2}) states that for the Wulff shapes $K_i\in \cK_o^n$ associated with the functions $h_i \in C^+(S^{n-1})$,  
\[ h_i \to h \in C^+(\sn) \qquad
\Longrightarrow\qquad K_i \to K,\] where $K$ is the Wulff shape
associated with $h$. Since we also know that ordinary volume on $\cK_o^n$ is continuous, we have that the volume $|\cdot|:C^+(S^{n-1}) \to (0,\infty)$ is continuous.

\section{Variational formulation}\label{sec:variational}

We construct a minimization problem so that its Euler-Lagrange equation is the desired measure equation for the weighted logarithmic Minkowski problem \eqref{e:weighted_meas}. Define the functional $\Phi_\mu:C^+_e(S^{n-1})\to (-\infty,\infty)$ by
\begin{align}\label{e:functional}
    \Phi_\mu(q) = \int_{\sn} \psi\left(\frac{q}{|[q]|^{1/n}}\right) d\mu.
\end{align}
for 
\begin{align}
    \psi(t) = \int_1^t \frac{1}{s\phi(s)} ds
\end{align}
defined as an analog to the logarithm in the logarithmic Minkowski problem. Recall that $\phi : (0,\infty) \to (0, \infty)$ is decreasing and bounded away from 0 and $\infty$.

Note that this functional is homogeneous of degree zero, so if a convex body $K$ minimizes the functional, then $cK$ also minimizes the functional. Then we can minimize the functional over convex bodies with volume 1. We can also normalize the measure $\mu$ such that $|\mu| = 1$. 
Once we have found the support function $h$ that minimizes the functional, we then choose a rescaling of the body such that 
\begin{align*}
    |K| = \int _{\sn} \frac{1}{\phi\left(\frac{h_K}{|K|^{1/n}}\right)} d\mu, 
\end{align*}
which is to say, a scaling $cK$ with 
\begin{align*}
    c = \left(\frac{\int_{\sn}\frac{1}{\phi\left(\frac{h_K}{|K|^{1/n}} \right)} d\mu}{\frac1n\int_{\sn}h_KdS_K}\right)^{1/n}.
\end{align*}

In the variational formulation, we use this form of Aleksandrov's Lemma, which was proven in Lemma 1 of \cite{haberl2010even}.
\begin{lemma}(Aleksandrov's lemma) \label{l:var-formula-wulff}
Suppose $I\subset\R$ is an open interval containing $0$, and that the
function $h_t=h(t,u):I\times
\sn\to(0,\infty)$ is continuous. If, as $t\to 0$, the convergence in
\[
\frac{h_t -h_0}{t}\ \to\ f=\left.\frac{\partial h_t}{\partial t}
\right\vert_{t=0},\
\]
is uniform on $\sn$, and if $K_t$ denotes the
Wulff shape associated with $h_t$, then
\[\lim_{t\to 0}\frac{|K_t|-|K_0|}{t}=\int_{\sn}f\,dS_{K_0}.\]
\end{lemma}

We use this to show that the body that minimizes our functional satisfies our desired measure equation. 

\begin{lemma}(Minimization Problem)\label{l:variational}
    Let $\mu$ be a finite, even Borel measure on $S^{n-1}$ with $|\mu|>0$. If $K_0 \in \mathcal{K}_e^n$ is an origin-symmetric convex body such that  
    \begin{align}\label{e:min-problem}
        \Phi_\mu(K_0) = \inf \{\Phi_\mu(Q) : \text{ $|Q|= 1$ and }  Q\in\mathcal{K}^n_e\},
    \end{align}
    then the measure $\mu$ is the weighted cone-volume measure of some dilation $cK_0$.
\end{lemma}

\begin{proof}

To check continuity of $\Phi_\mu$, we observe that $\psi$ is continuous, and $V:C^+_e(S^{n-1})\to (0,\infty)$ is also continuous.

We want to show that when considering the class of possible variations $q$, we can actually restrict to the class of support functions of origin-symmetric convex bodies $h_K.$ Consider $q\in C_e^+(S^{n-1})$, and let $K$ be the Wulff shape associated with $q$. Then $|[q]| = |[h_K]| = |K|$ and $h_K \leq q$. Since $\psi$ is increasing, we see that $\Phi_\mu(h_K)\leq \Phi_\mu(q) $. In searching for the minimizer, we can restrict our search to support functions.

If the body minimizes this functional, we will have $\left.\frac{d}{dt}\right|_{t=0}\Phi_\mu(K_t) = 0$ for the minimizing support function $h_{K_0}$. For simplicity, we will denote $h_{K_0}$ by $h_0$.

Consider any fixed function $f\in C_e(S^{n-1})$ and define its corresponding family of perturbations $h_t = h_0 + tf$ so $h_t \in C^+_e(S^{n-1})$. Then $\frac{h_t - h_0}{t}$ converges uniformly to $f$. 
Let $K_t$ denote the Wulff shape of $h_t$.  We can use Lemma \ref{l:var-formula-wulff} to conclude that our functional is differentiable at $t=0$. 

Recall the functional
\begin{align*}
    \Phi_\mu(h_t) = \int_{\sn} \psi\left(\frac{h_t}{|K_{t}|^{1/n}}\right) d\mu.
\end{align*}
We calculate 
\begin{equation*}
    \left.\frac{d}{dt}\right|_{t=0}\Phi_\mu(h_0) =  0.
\end{equation*}
We know the derivative of volume from the above Lemma \ref{l:var-formula-wulff}, so we get 

\begin{equation*}
    \int_{\sn} \psi'\left(\frac{h_0}{|K_0|^{1/n}} \right) \frac{1}{\int_{\sn} \psi'\left(\frac{h_0}{|K_0|^{1/n}} \right) h_0 d\mu} f d\mu = \frac 1n \frac{1}{|K_0|} \int_{\sn} fdS_0
\end{equation*}
Since this is true for all choices of $f$ (for $h_t$ continuously differentiable) and we know $|K| = \frac1n  \int_{\sn}h_KdS_K$, we have 
\begin{equation*}
    \frac{\psi'\left(\frac{h_0}{|K_0|^{1/n}} \right)}{\int_{\sn} \psi'\left(\frac{h_0}{|K_0|^{1/n}} \right) h_0 d\mu} d\mu = \frac{1}{n|K_0|} dS_{K_0} = \frac{1}{\int_{\sn} h_0 dS_{K_0}} dS_{K_0}
\end{equation*}
for the minimizer $K_0$. 
Now we use that $\psi(t) = \int_1^t \frac{1}{s\phi(s)}ds$, so $\psi'(t) = \frac{1}{t\phi(t)}$, to obtain
\vskip 2pt
\begin{equation*}
    \frac{1}{\frac{h_0}{|K_0|^{1/n}}\phi\left(\frac{h_0}{|K_0|^{1/n}} \right)} \frac{1}{\int_{\sn}\frac{1}{\phi\left(\frac{h_0}{|K_0|^{1/n}} \right)} \frac{|K_0|^{1/n}}{h_0} h_0 d\mu} d\mu
    = \frac{1}{\int_{\sn} h_0 dS_{K_0}} dS_{K_0}
\end{equation*}
Simplifying, we see that the minimizer solves 
\begin{equation*}
    \frac{ \frac{1}{\phi\left(\frac{h_0}{|K_0|^{1/n}} \right)} }{\int_{\sn}\frac{1}{\phi\left(\frac{h_0}{|K_0|^{1/n}} \right)} d\mu} d\mu = \frac{h_0 }{\int_{\sn} h_0 dS_{K_0}}dS_{K_0}.
\end{equation*}
Rearranging, we have 
\begin{align*}
    \frac1n\frac{\int_{\sn}h_0dS_{K_0}}{\int_{\sn}\frac{1}{\phi\left(\frac{h_0}{|K_0|^{1/n}} \right)} d\mu } d\mu= \phi\left(\frac{h_0}{|K_0|^{1/n}} \right) \frac1n  h_0 dS_{K_0} = dV_{K_0}^{(\phi)} .
\end{align*}
Now consider a rescaling $cK_0$ with support function $ch_0$ for some constant $c>0$, so we have
\begin{align*}
    dV_{cK_0}^{(\phi)} = \frac1n \frac{c^n\int_{\sn}h_0dS_{K_0}}{\int_{\sn}\frac{1}{\phi\left(\frac{h_0}{|K_0|^{1/n}} \right)} d\mu } d\mu.
\end{align*}
Choose $c$ such that the coefficient is 1, i.e., 
\begin{align*}
    c = \left(\frac{ \int_{\sn}\frac{1}{\phi\left(\frac{h_0}{|K_0|^{1/n}} \right)} d\mu}{\frac1n\int_{\sn}h_0 dS_{K_0}}\right)^{1/n}.
\end{align*}
For the new body $\widetilde{K} = cK_0$ with support function $\widetilde{h} = ch_0$, we have   
\begin{align*}
    dV_{\widetilde{K}}^{(\phi)} = \phi\left(\frac{\widetilde{h}}{|\widetilde{K}|^{1/n}} \right)dV_{\widetilde{K}} = d\mu. 
\end{align*}
Then the body $\widetilde{K}$ solves the weighted logarithmic Minkowski problem as desired.

Equivalently, as discussed above, we can impose 
\begin{align*}
    |K| =  \int _{\sn} \frac{1}{\phi\left(\frac{h_K}{|K|^{1/n}}\right)} d\mu
\end{align*}
to get the same result as rescaling by $c$. This corresponds to the same condition in the original logarithmic Minkowski paper, where they scaled the body to have volume 1 for $\mu$ a probability distribution and constant $\phi \equiv 1 $.
    
\end{proof}

\section{Coercivity under weighted subspace concentration condition}\label{sec:compact2}

In this section, we show that the minimizing sequence of this functional is bounded in diameter. Compared to the corresponding proof of the logarithmic Minkowski problem \cite{BLYZ13jams}, we need to impose an extra condition on the maximum percentage of allowable concentration over all subspaces. Recall that we can take $\mu$ to be a probability measure by dividing by the mass of $\mu$. 

\begin{lemma}\label{l:crosslimit2} (Cross-Polytope Coercivity)
Suppose $\mu$ is a probability measure that satisfies the weighted subspace concentration inequality: for all subspaces $\xi_i$ with dimension $i$, 
\begin{equation}
        \frac{\mu(\xi_i\cap S^{n-1})}{\mu(S^{n-1})}< \frac{1+\sqrt{r_\phi}}{2} \frac{i}{i+(n-i)r_\phi}.
\end{equation}
 For each positive integer $k$,
let $u_{1,k},\ldots,u_{n,k}$ be an orthonormal basis of $\R^n$, and
suppose that $ h_{1,k}, \ldots, h_{n,k} $ are $n$ sequences of
positive real numbers
such that
$h_{1,k}\leq \cdots\leq h_{n,k}$, $\lim\limits_{k\to\infty}h_{n,k}=\infty$, and
$|Q_k| = \frac{2^n}{n!}h_{1,k}\cdots h_{n,k} = 1$.
\vskip 6pt

Then, for the cross-polytopes
$Q_k=[\pm h_{1,k}u_{1,k},\ldots,\pm h_{n,k}u_{n,k}]$, the sequence
$$
\Phi_\mu(Q_k) = \int_{\sn} \psi\left(\frac{h_{Q_k}}{|Q_k|^{1/n}}\right) d\mu \to \infty.
$$
\end{lemma}

We will need three lemmas first. The first is an adaptation of Lemma 6.1 in \cite{BLYZ13jams}.

Since each subspace satisfies the weighted subspace concentration inequality, there is a positive amount of space available between the maximum concentration and the allowed concentration. We take advantage of this space by keeping track of the maximum concentration $\lambda$ compared to the available space $a_i$, which will both be defined below. Later, we will think of $\alpha_i$ as the proportion of $\mu$ on subspaces increasing in dimension along the standard basis, $\alpha_i = \mu(A_{i,\eta_o})$, to be defined precisely using the Sphere Partition Lemma \ref{l:sphere_partition2}.

\begin{lemma}\label{l:alphas2} (Concentration Proportion)

    Consider $0<r_\phi\leq1$. If real $\alpha_1,...,\alpha_n \geq 0$ satisfy
    \begin{align*}
        &\alpha_1+...+\alpha_i < \frac{1+\sqrt{r_\phi}}{2} \frac{i}{i+(n-i)r_\phi}, \text{\qquad for all } i = 1,...,n-1, \text{\qquad and}\\
        &\alpha_1 + ... + \alpha_n = 1,
    \end{align*}

then there exists $\lambda$ such that $0 \leq \lambda < \frac{1+\sqrt{r_\phi}}{2}$, and if we define

\[ \beta_i = \alpha_i - a_i\lambda, \text{\qquad for all } i = 1,...,n-1, \text{\qquad with \quad} \beta_n = \lambda-a_n\lambda  + \alpha_n -1, \]
we have
\begin{align}\label{e:betas}
    & \beta_1+...+\beta_i \leq 0, \text{\qquad for all } i = 1,...,n-1, \text{\qquad and}\\
    &\beta_1 + ... + \beta_n = 0. \label{e:betas2}
\end{align}

\end{lemma}

\begin{proof}
    Let $b_i = \dfrac{i}{i+(n-i)r_\phi}$, so $ \dfrac{\alpha_1+...+\alpha_{i}}{b_i} < \frac{1+\sqrt{r_\phi}}{2}$ for all $i$. Then there exists some index $i_0$ with maximal concentration such that for all $i$
    
    \[\frac{\alpha_1+...+\alpha_{i}}{b_i} \leq \frac{\alpha_1+...+\alpha_{i_0}}{b_{i_0}} ,\] 
    so set this maximal concentration 
    \begin{align*}
        \dfrac{\alpha_1+...+\alpha_{i_0}}{b_{i_0}} =: \lambda < \frac{1+\sqrt{r_\phi}}{2}.
    \end{align*} 
    Note that \[b_i =\dfrac{i}{i+(n-i)r_\phi}  = \dfrac{1}{1+\left ( \frac{n}{i} - 1\right)r_\phi },\]
    so we can easily see that the $b_i$ are increasing, with $b_{i+1} > b_i$. Then let $a_i$ be the incremental differences in $b_i$, so $b_1 = a_1$, $b_2 = a_1+ a_2$, ... $b_{n-1} = a_1+....+a_{n-1}$, and $b_n = 1 = a_1+...+a_n$. The $a_i$ are decreasing with
    \begin{equation}
        a_i := b_i - b_{i-1}.
    \end{equation}
    For $i<n$, we let 
    \begin{align*}
        \beta_i := \alpha_i - a_i\lambda ,
    \end{align*}
     which represents how much wiggle room is left over in each dimension.
     
    Then we can see that 
    \[\beta_1+...+\beta_i = \alpha_1+...+\alpha_i - (a_1+...+a_i)\lambda = \alpha_1+...+\alpha_i - b_i\lambda \leq 0.\]
    We let
    \begin{align*}
        \beta_n := \lambda-a_n\lambda  + \alpha_n -1,
    \end{align*}
    so we have
    \[\beta_n  = \lambda(1-a_n) - (1-\alpha_n) = \lambda b_{n-1}-(\alpha_1+...+\alpha_{n-1}) \geq 0.\] 
    Finally, we can see that 
    \[\beta_1+...+\beta_n = \alpha_1+...+\alpha_n - (a_1+...+a_n)\lambda - (1-\lambda) = 1 - \lambda - (1-\lambda) = 0.\]

\end{proof}

In the following proof, we will use 
\begin{align}
\alpha_i &= \beta_i + a_i\lambda,\  \text{for all  $i=1,\ldots,n-1$,}\quad
\text{and} 
\label{eqn:alphai}\\
 \  \alpha_n &= \beta_n + a_n\lambda + 1-\lambda. \label{eqn:alphan}
\end{align}
We will also need this lemma from the logarithmic Minkowski paper, but with a new choice of $\eta_o$. 

\begin{lemma}\label{l:sphere_partition2} (Sphere Partition)

Suppose $\mu$ is a probability measure  on $S^{n-1}$ that satisfies the strict
subspace concentration inequality \eqref{eqn:Rcond}.
For each positive integer $k$,
let $u_{1,k},\ldots,u_{n,k}$ be an orthonormal basis of $\R^n$, and
suppose that $ h_{1,k}, \ldots, h_{n,k} $ are $n$ sequences of
positive real numbers. Let a sequence of cross-polytopes $Q_k=[\pm h_{1,k}u_{1,k},\ldots,\pm h_{n,k}u_{n,k}]$. Take suitable subsequences so that $\lim\limits_{k\to \infty} u_{i,k} = u_i \in \sn$ for all $i = 1, ..., n$.

Then there exists $\eta_o$ small enough such that for all $i=1,\ldots,n$,
 \begin{equation}\label{e:cross-support-estimate}
 h_{Q_k}(u)\geq \frac {\eta_o} 2 h_{i,k},
\end{equation}
 for sufficiently large $k$, and $u\in A_{i,\eta}$, the disjoint partition of  $S^{n-1}$, with
\[
{A}_{i,\eta}=\{v\in S^{n-1}:\,
|v\cdot u_i|\geq \eta
\mbox{ \ and $|v\cdot u_j|<\eta$ for $j>i$}\}, \quad i=1,\ldots,n.
\]
\end{lemma}

Refer to Lemma 6.2 in \cite{BLYZ13jams} for a detailed proof that 
\begin{align*}
    \lim_{\eta\to 0^+}\mu(A_{i,\eta}) = \mu(S^{n-1}\cap (\xi_i\setminus \xi_{i-1})).
\end{align*}
For this partition, we choose ${\eta_o}\in(0,1/\sqrt{n})$ small enough to satisfy
\begin{equation*}
\sum_{j=1}^i \mu\left({A}_{j,{\eta_o}} \right)< \frac{1 + \sqrt{r_\phi}}{2} \frac{i}{i+(n-i)r_\phi},
\qquad\text{for all  $i=1,\ldots,n-1$.}
\end{equation*}

Letting $\alpha_j=\mu({A}_{j,{\eta_o}})$, for $j=1,\ldots,n$,
Lemma~\ref{l:alphas2} yields
a $\lambda \in \left[0,\frac{1+\sqrt{r_\phi}}{2} \right)$ such that the $\beta_i$ defined above satisfy our desired properties \eqref{e:betas} and \eqref{e:betas2}.
(Note that ${\eta_o}$ and $\lambda$ are positive
numbers independent of sequence index $k$.)

Now we prove bounds for the asymptotics of $\phi$. Recall that $\phi$ is bounded and has the endpoint limits $\phi(0)$ and $\phi(\infty)$.
Recall also that we define $\psi$ as a weighted logarithm
\[
\psi(t) = \int_1^t \frac{1}{s \phi(s)} ds.
\]

\begin{lemma}\label{l:psi_asymp} (Log-like Asymptotics)

    For weighted log $\psi(t)$ defined as above, 
    \begin{align*}
         \lim_{t\to 0}\frac{\psi(t)}{\log(t)} = \frac{1}{\phi(0)} \quad \text{ , equivalently } \psi(t) = \log(t)\left(\frac{1}{\phi(0)} + o(1)\right), \text{ as } t\to 0,
    \end{align*}
     and 
     \begin{align*}
         \lim_{t\to \infty}\frac{\psi(t)}{\log(t)} = \frac{1}{\phi(\infty)} \quad \text{ , equivalently } \psi(t) = \log(t)\left(\frac{1}{\phi(\infty)} + o(1)\right) \text{ as } t\to \infty
     \end{align*}
\end{lemma}
\begin{proof}
    We first consider $t \to 0$. Fix $\eps > 0$, then we want to find $t_0$ such that for $t < t_0$, we have $\left|\psi(t) - \frac{1}{\phi(0)}\log(t)\right| < \left|\eps \log(t)\right|$.

    Since $\frac{1}{\phi}$ is continuous at 0, we know there exists $\delta \in (0,1)$ such that $\left|\frac{1}{\phi(s)} -\frac{1}{\phi(0)}\right| < \frac{\eps}{2}$ for $|s| <\delta.$ Then 
    \begin{align*}
        \left|\psi(t) - \frac{1}{\phi(0)}\log(t)\right|&\leq \left|\int_1^\delta \frac1s \left(\frac1{\phi(s)} - \frac1{\phi(0)}\right)  ds\right|  + \left|\int_\delta^t \frac1s \left(\frac1{\phi(s)} - \frac1{\phi(0)}\right) ds\right|\\
        &\leq \left|\int_1^\delta \frac1s \left(\frac1{\phi(s)} - \frac1{\phi(0)}\right) ds\right| + \left|\frac{\eps}{2}\log(\delta)\right| + \left|\frac{\eps}{2}\log(t)\right| 
    \end{align*}
    Then choose $t_0$ such that 
    \begin{align*}
        \left|\int_1^\delta \frac1s \left(\frac1{\phi(s)} - \frac1{\phi(0)}\right) ds\right| + \left|\frac{\eps}{2}\log(\delta)\right| \leq \left|\frac{\eps}{2}\log(t_0)\right|.
    \end{align*}
    We have, as desired,
    \begin{align*}
        \psi(t) = \log(t)\left(\frac{1}{\phi(0)} + o(1)\right) .
    \end{align*}
    The second part is proved in the same way.
\end{proof}

Now we begin the proof of the main coercivity result, Lemma \ref{l:crosslimit2}. We show that for a sequence of cross polytopes $Q_k$ with axes $h_{1,k}\leq...\leq h_{n,k}$, if $\lim\limits_{k\to\infty} h_{n,k} = \infty$, then $\Phi_\mu(Q_k)\to \infty$ also, so this sequence cannot be the minimizing sequence of $\Phi_\mu$. Thus the minimizing sequence of bodies must be bounded, which means we can use the Blaschke selection theorem to find the limiting body.

\begin{proof}
Recall that $\Phi_\mu(Q_k)$ is defined such that 
\begin{align*}
    \Phi_\mu(h_{Q_k}) = \int_{\sn} \psi\left(\frac{h_{Q_k}}{|Q_k|^{1/n}}\right) d\mu = \int_{\sn} \psi\left(h_{Q_k}\right) d\mu
\end{align*} since we first normalize such that $|Q_k| = 1$.
We show that if $\lim\limits_{k\to\infty} h_{n,k} = \infty$, then $\Phi_\mu(h_{Q_k})\to \infty$. For convenience in summation by parts notation later, define $h_{n+1,k} = 1$. We first use the sphere partition $\{A_{i,\eta_o}\}$ defined in Lemma \ref{l:sphere_partition2} (Sphere Partition).
\begin{align*}
    &\int  \psi\left(h_{Q_k}\right)d\mu = \sum_{i=1}^{n} \int_{A_{i,\eta_o}} \psi \left( h_{Q_k} \right) d\mu\\
    \intertext{Since we defined $\{A_{i,\eta_o}\}$ to be a partition of the sphere with parameter $\eta_o$ sufficiently small, the support function is bounded below by the axes as shown in Lemma \ref{l:sphere_partition2}.  And $\psi$ is increasing, so}
        &\geq     \sum_{i=1}^{n} \int_{A_{i,\eta_o}} \psi \left( \frac{\eta_o}{2}h_{i,k}\right) d\mu\\
    \intertext{The lower bound is constant on each partition piece,}
        &= \sum_{i=1}^{n} \mu(A_{i,\eta_o})\psi\left(\frac{\eta_o}{2}h_{i,k}\right)\\
    \intertext{From the decomposition of $\alpha_i = \mu(A_{i,\eta_o})$ in  Lemma \ref{l:alphas2} (see \eqref{eqn:alphai} and \eqref{eqn:alphan}),}
        &= \sum_{i=1}^{n} \beta_i \psi\left(\frac{\eta_o}{2}h_{i,k}\right) 
        + \lambda \sum_{i=1}^{n} a_i \psi\left(\frac{\eta_o}{2}h_{i,k}\right) 
        + (1-\lambda)\psi\left(\frac{\eta_o}{2}h_{n,k}\right)\\
    \intertext{Using summation by parts on the $\beta$ term as in the original proof,}
        &= \sum_{i=1}^{n}(\beta_1+\cdots+\beta_i)\left(\psi \left(\frac{\eta_o}{2}h_{i,k}\right)-\psi \left(\frac{\eta_o}{2}h_{i+1,k}\right)\right) 
        + \lambda\sum_{i=1}^{n} a_i  \psi\left(\frac{\eta_o}{2}h_{i,k}\right) 
        + (1-\lambda) \psi\left(\frac{\eta_o}{2}h_{n,k}\right)\\
    \intertext{The $\beta$ terms are nonpositive \eqref{e:betas} and \eqref{e:betas2}, the $h_{i,k}$ are ordered in $i$, and $\psi$ is increasing. Then the first sum is nonnegative, and we have } 
        & \geq \lambda\sum_{i=1}^{n} a_i  \psi\left(\frac{\eta_o}{2}h_{i,k}\right) + (1-\lambda) \psi\left(\frac{\eta_o}{2}h_{n,k}\right)\\
    \intertext{Then by Lemma \ref{l:psi_asymp} ($\psi$ Asymptotics), we can consider $\psi$ in the limit, with $h_{1,k},...,h_{m,k}\to 0$, $h_{m+1,k},..., h_{j-1,k}$ bounded, and $h_{j,k},...,h_{n,k}\to \infty$ along a subsequence as $k\to \infty$, for some indices $1\leq m <j \leq n$.  }
        & =  \lambda \left[\sum\limits_{i=1}^m \frac{a_i}{\phi(0)}\log\left(\frac{\eta_o}{2}h_{i,k}\right) 
        + C_1 
        + \sum\limits_{i=j}^n \frac{a_i}{\phi(\infty)}\log\left(\frac{\eta_o}{2}h_{i,k}\right)\right] 
        + \frac{1-\lambda}{\phi(\infty)}\log\left(\frac{\eta_o}{2}h_{n,k}\right) + o(\log(h_{n,k})) \\
    \intertext{where $C_1$ refers to the bounded terms in the middle that we can ignore when we consider the limit since $\log(h_{n,k})\to\infty$ as $k\to\infty$.  Then, since $a_i$ are decreasing and $\log(h_{i,k}) < 0$ for the indices where $h_{i,k}\to 0$, we replace the $a_i$ with $a_1$ in the first term, so we can combine the corresponding logarithms. $C_2$ comes from simplifying the constants in the logarithms.}
        &\geq \lambda \left[ \frac{a_1}{\phi(0)}\log\left(h_{1,k}\cdots h_{j-1,k}\right) +\sum\limits_{i=j}^n \frac{a_i}{\phi(\infty)}\log\left(h_{i,k}\right) \right] + \frac{1-\lambda}{\phi(\infty)}\log\left(h_{n,k}\right) + C_2 \\
    \intertext{Since $Q_k$ is a cross-polytope, and briefly suppressing the $k$ index, $|Q_k| = 1 = \frac{2^nh_1\cdots h_n}{n!}$, then $\frac{n!}{2^nh_j\cdots h_n} = h_1\cdots h_{j-1} \leq C_3h_1\cdots h_m$, we have }
        &\geq \lambda \left[ \frac{a_1}{\phi(0)}\log\left(\frac{n!}{C_32^nh_{j,k}\cdots h_{n,k}}\right) + \sum_{i=j}^n \frac{a_i}{\phi(\infty)}\log(h_{i,k})  \right] +\frac{1-\lambda}{\phi(\infty)}\log(h_{n,k})+C_2\\
    \intertext{Collecting all constants into $C_4$,}
        &= \lambda \left[ \sum_{i = j}^n \left(\frac{a_i}{\phi(\infty)} - \frac{a_1}{\phi(0)}\right)\log(h_{i,k})   \right] + \frac{1-\lambda}{\phi(\infty)}\log(h_{n,k}) + C_4
\end{align*}
    Since the $a_i$ are decreasing, we have that 
\begin{align*}
    A_i := \frac{a_i}{\phi(\infty)} - \frac{a_1}{\phi(0)}
\end{align*}
     are decreasing. We also have that the $h_{i,k}$ are ordered, with $h_{i,k}\leq h_{n,k}$ in particular. When $A_i<0$, $A_i\log(h_{i,k}) \geq A_i\log(h_{n,k})$. When $A_i>0$, we discard these positive terms because we do not know how they grow compared to $\log(h_{n,k})$, so we focus on $A_i<0$. We have a negative term and a positive term that we need to compare.

    \begin{align*}
        & \geq  \lambda \left[ \sum_{\substack{j\leq i \leq n \\
    A_i < 0}} \left(\frac{a_i}{\phi(\infty)} - \frac{a_1}{\phi(0)}\right)   \right]\log(h_{n,k}) + \frac{1-\lambda}{\phi(\infty)}\log(h_{n,k}) +C_4\\*[1.5ex]
        &= \left[ \frac{1}{\phi(\infty)} + \lambda\left( \sum_{\substack{j\leq i \leq n \\
    A_i < 0}} \left(\frac{a_i}{\phi(\infty)} - \frac{a_1}{\phi(0)}\right) - \frac{1}{\phi(\infty)}\right) \right]\log(h_{n,k}) + C_4
\end{align*}

We want to show that $\Phi_\mu \to \infty $ as $h_{n,k} \to \infty$ (as $k\to \infty$), so we need 
\begin{align*}
    \frac{1}{\phi(\infty)} + \lambda\left( \sum_{\substack{j\leq i \leq n \\ A_i < 0}} \left[\frac{a_i}{\phi(\infty)} - \frac{a_1}{\phi(0)}\right] - \frac{1}{\phi(\infty)}\right) > 0.
\end{align*}
This means $\lambda$ must be bounded above, for $r_\phi = \frac{\phi(\infty)}{\phi(0)}$, by
\begin{align*}
    \lambda < \lambda^*(n) := \frac{1}{1 - \sum\limits_{\substack{j\leq i \leq n \\ A_i < 0}} (a_i - a_1r_\phi)}
\end{align*}
In order to provide a nice, closed expression for $\lambda^*$, we take $n\to\infty$. For $n<\infty$, the bound will be looser (bigger) but will be in this implicit form. We justify this below.

The index at which $A_i$ becomes negative is the same as the index that maximizes \\$\sum\limits_{i = n-k+1}^n (a_1r_\phi - a_i)$. In addition, the maximum sum over all possible $j$ will be bigger than the maximum on a restriction, so we have 
\begin{align*}
    - \sum\limits_{\substack{j\leq i \leq n \\ A_i < 0}} (a_i - a_1r_\phi) = \sum\limits_{\substack{j\leq i \leq n \\ -A_i > 0}} (a_1r_\phi - a_i) \leq \max\limits_{0\leq k \leq n}\sum\limits_{i = n-k+1}^n (a_1r_\phi - a_i),
\end{align*}
where $k$ represents the number of negative terms. Then, since we defined $a_i = b_i - b_{i-1}$, we have 
\begin{align*}
        \sum\limits_{i = n-k+1}^n (a_1r_\phi - a_i)&= k(a_1r_\phi) - (1-b_{n-k})\\
    \intertext{We want to compare the discrete setting with the continuous limit, so instead of $k$, we use $x = \frac kn$. We also plug in the definitions for $b_i = \frac i{i+(n-i)r_\phi}$ and $a_i = b_i - b_{i-1}.$}
        &= xn\frac1{1+(n-1)r_\phi}r_\phi - (1-\frac{n-xn}{n-xn+xnr_\phi})\\*[1.5ex]
        &= x\frac{nr_\phi}{1+(n-1)r_\phi} - \frac{xr_\phi}{1-x+xr_\phi} \\
        \intertext{In the limit as $n\to\infty$, we have }
        &\xrightarrow{n\to\infty} x - \frac{xr_\phi}{1-x+xr_\phi}
\end{align*}
We want to compare this sum in the discrete setting and in the continuous limit setting. Since the second term is the same in both, we just observe that $r_\phi<1$, so $nr_\phi = (n-1)r_\phi+r_\phi<(n-1)r_\phi+1$, so the sum in the denominator is greater in the continuous limit setting. Thus, we have that 
\begin{align*}
    \lambda^*(n=\infty) < \lambda^*(n).
\end{align*}
Thus, we see that the continuous limit is an unnecessary strengthening of the assumption for simplicity in the final bound.

Now to take the maximum, we have shown above that 
\begin{align*}
    \lambda^*(n=\infty) = \frac{1}{1+\max\limits_{x\in(0,1]}(x - \frac{xr_\phi}{1-x+xr_\phi})}.
\end{align*}
We can differentiate the sum in the denominator to find the critical value of $x$ to be \[x^* = \frac{1-\sqrt{r_\phi}}{1-r_\phi} = \frac{1}{1+\sqrt{r_\phi}}.\]
Plugging this in, we see that 
\begin{align*}
    x - \frac{xr_\phi}{1-x+xr_\phi} &=  \frac{1}{1+\sqrt{r_\phi}} - \frac{1}{1+\sqrt{r_\phi}}\frac{r_\phi}{(1-(1-r_\phi)\frac{1-\sqrt{r_\phi}}{1-r_\phi})}\\
    &= \frac{1-\sqrt{r_\phi}}{1+\sqrt{r_\phi}}
\end{align*}
Finally, we have 
\begin{align*}
    \lambda^*(n=\infty) = \frac{1}{1+\frac{1-\sqrt{r_\phi}}{1+\sqrt{r_\phi}}} = \frac{1+\sqrt{r_\phi}}{2} < \lambda^*(n).
\end{align*}

In this paper, we will refer to $\lambda^*(n=\infty) = \lambda^*$ since this provides us with a closed form, even though we recognize that this is an unnecessary strengthening of the condition.

Recall that 
\begin{align*}
    \lambda = \max\limits_i \frac{\max\limits_{\xi_i} \frac{\mu(\xi_i\cap S^{n-1})}{\mu(S^{n-1})}}{b_i} < \lambda^*(n=\infty),
\end{align*}
which is what we assumed in \eqref{eqn:Rcond}.
This proof holds for measures such that for all dimension-$i$ subspaces $\xi_i$,
\begin{align*}
   \frac{\mu(\xi_i\cap S^{n-1})}{\mu(S^{n-1})}  < \lambda^* b_i = \frac{1+\sqrt{r_\phi}}{2} \frac{i}{i+(n-i)r_\phi} .
\end{align*}
\end{proof}
We want to show that there exist measures which are covered by the condition in \eqref{eqn:Rcond} but not by the condition in \eqref{eqn:incond}. 
We need to check for which values of $i$ and $n$ we have 
\begin{align*}
    \lambda^* b_i = \frac{1+\sqrt{r_\phi}}{2} \frac{i}{i+(n-i)r_\phi}  > \frac in,
\end{align*}
so we want to find $i$ such that 
\begin{align*}
    n(1+\sqrt{r_\phi}) > 2i + 2nr_\phi - 2ir_\phi\\
    \intertext{Solving for $i$,}
    \frac{1+\sqrt{r_\phi} - 2r_\phi}{2-2r_\phi} n &> i\\*[1.5ex]
    \frac{(1+2\sqrt{r_\phi})(1-\sqrt{r_\phi})}{2(1-\sqrt{r_\phi})(1+\sqrt{r_\phi})}n = \frac{1+2\sqrt{r_\phi}}{2(1+\sqrt{r_\phi})}n &>i.
\end{align*}
This means that for the dimensions $i$ such that 
\begin{align*}
    i < i^*:= \frac{1+2\sqrt{r_\phi}}{2(1+\sqrt{r_\phi})}n  ,
\end{align*}
the subspace concentration condition in \eqref{eqn:Rcond} is less strict than the condition required in \eqref{eqn:incond}. Note that this condition is increasing in $r_\phi$, so we see that 
\begin{align*}
    \text{as } &r_\phi \to 0, \text{ then } \frac{i^*}n \to \frac 12 , \text{ so less strict for } i < \frac12 n, \\
    \text{and as } &r_\phi \to 1, \text{ then } \frac{i^*}n \to \frac34, \text{ so less strict for } i <  \frac34 n.
\end{align*}
Then we can see that this alternative proof covers measures satisfying a weaker condition in the lower-dimensional subspaces but a stricter condition in the remaining higher-dimensional subspaces. 

Consider an illustrative example where $r_\phi = \frac{\phi(\infty)}{\phi(0)}= 0.25$ and $n=10$. The exact $\lambda$ threshold is $\lambda^*(n=10) \approx 0.841$, whereas the simplified $\lambda$ threshold from the continuous limit is $\lambda^*(n=\infty) = \frac{1+\sqrt{r_\phi}}{2}=  0.75$.

\section{Counterexample for coercivity with weaker bound}\label{sec:counterex}

We provide a counterexample that illustrates why this proof approach fails if we only assume 
\begin{align}\label{e:bi_meas_conc}
    \frac{\mu(\xi_i\cap S^{n-1})}{\mu(S^{n-1})}<  b_i.
\end{align}
We consider a measure that satisfies  \eqref{e:bi_meas_conc}
for a piecewise weight function $\phi$. We show that $\Phi_\mu(Q_k)\to -\infty$ for a sequence of polytopes with $Q_k = [\pm h_1e_1, \pm h_2e_2, \pm h_3e_3]$, $h_3\to \infty$. Thus, we have a minimizing sequence that is not bounded in diameter, so we cannot use the Blaschke selection theorem to solve our measure equation. This helps to explain why we introduced the $\lambda^*$ condition to the coercivity proof.

Let $n=3$ and consider $\phi$ such that $\phi(0) = 2$ and $\phi(\infty) = 1$, such as $\phi(s) = \frac{s+2}{s+1}$,
so $r_\phi = \frac{\phi(\infty)}{\phi(0)} = \frac12.$

Let $\mu$ be a symmetric measure with 
\begin{align*}
    \frac{\mu(\pm e_1\cap S^{n-1})}{\mu(S^{n-1})} &= \frac 12 - \epsilon\\
    \frac{\mu(\pm e_2\cap S^{n-1})}{\mu(S^{n-1})} &= \frac3{10}\\
    \frac{\mu(\pm e_3\cap S^{n-1})}{\mu(S^{n-1})} &= \frac15 + \epsilon.
\end{align*}

We check that $\mu$ satisfies the subspace concentration condition for $i = 1,2$:
\begin{align*}
    \frac{\mu(\xi_i\cap S^{n-1})}{\mu(S^{n-1})} < \frac{i}{i+(n-i)\frac{\phi(\infty)}{\phi(0)}}
\end{align*}
We have for all one- and two-dimensional subspaces $\xi_1$ and $\xi_2$,
\begin{align*}
    \frac{\mu(\xi_1\cap S^{n-1})}{\mu(S^{n-1})} \leq \frac{\mu(\pm e_1\cap S^{n-1})}{\mu(S^{n-1})} &= \frac 12 - \epsilon <\frac{1}{1+2r_\phi} = \frac{1}{1+2(1/2) } = \frac 12\\
    \frac{\mu(\xi_2\cap S^{n-1})}{\mu(S^{n-1})} \leq \frac{\mu((\pm e_1\cup \pm e_2)\cap S^{n-1})}{\mu(S^{n-1})} &= \frac45 - \epsilon < \frac{2}{2+r_\phi} = \frac{2}{2+1/2} = \frac45.
\end{align*}

Then consider a sequence of cross-polytopes $Q_k = [\pm h_1e_1, \pm h_2e_2, \pm h_3e_3]$ with 
\begin{align*}
    h_1 &= e^{-2k/3}\\
    h_2 &= e^{-k/3}\\
    h_3 &= \frac 34 e^k.
\end{align*}
Then the volume $|Q_k| = \frac{2^3h_1h_2h_3}{3!} = 1$. And we have the functional
\begin{align*}
    \Phi_\mu&(h_{Q_k}) = \int_{\sn} \psi\left(\frac{h_{Q_k}}{|Q_k|^{1/3}}\right) d\mu\\*[1.5ex]
    &= \sum_{i=1}^{3} \mu(A_{i,\eta_o})\psi\left(\frac{h_{i,k}}{|Q_k|^{1/3}}\right)\\*[1.5ex]
    \intertext{Using the $\phi$ asymptotics in Lemma \ref{l:psi_asymp}, this approaches}
    & = \left(\frac 12 - \epsilon\right)\frac{1}{\phi(0)}\log(e^{-2k/3}) + \left(\frac3{10}\right)\frac{1}{\phi(0)}\log(e^{-k/3}) + \left(\frac15 + \epsilon\right)\frac{1}{\phi(\infty)}\log\left(\frac 34 e^k\right)+o(k)\\*[1.5ex]
    &= \frac{1}{\phi(0)}\left[-\left(\frac 12 - \epsilon\right)\frac{2k}{3} - \left(\frac3{10}\right)\frac{k}{3}\right] + \frac{1}{\phi(\infty)}\left(\frac15 + \epsilon\right)k + \frac{1}{\phi(\infty)}\left(\frac15 + \epsilon\right)\log\left(\frac 34\right)\\
    \intertext{Since $\phi(0) = 2$ and $\phi(\infty) = 1,$}
    & = \left(-\frac1{60} + \frac43 \epsilon \right)k + C
\end{align*}
Since $k \to \infty,$ we just need $0 < \epsilon < \frac1{80}$ to have
\begin{align*}
    \Phi_\mu(h_{Q_k}) &\to -\infty.
\end{align*}

This gives us an unbounded minimizing sequence, which means we cannot use the Blaschke selection theorem to extract a convergent subsequence. We can see that \eqref{e:bi_meas_conc} is not sufficient to use this proof technique to imply existence.

Because of the gap between $\phi(0)$ and $\phi(\infty)$, the collapsing axes are weighted less than the expanding axes, so there exist bodies which are able to collapse quickly due to this smaller weight. Unlike in the classic logarithmic Minkowski problem, the uneven weighting makes it easy to lose the balance between collapsing and expanding axes. This is why we are forced to use the worst-case rate of the collapsing axes by finding $x^*\in(0,1]$, the proportion of negative coefficients, which is related to the proportion of collapse.

Not only does this approach fail because the functional is not coercive, but we show now that this measure admits no origin-symmetric solution. Thus, the necessary condition \eqref{e:necessary} is not a sufficient condition.

To show this, suppose for contradiction that there exists $K \in \cK_e$ such that
\begin{align*}
    \mu = V_K^{(\phi)} = \frac 13 \phi\left (\frac{h_K}{|K|^{1/3}}\right) h_K S_K.
\end{align*}
Since the multiplier in front of $S_K$ is positive, it must be that $S_K$ is also supported on $\{ \pm e_1, \pm e_2, \pm e_3 \}$. Then $K$ must be an axis-aligned box by the uniqueness of the classical Minkowski problem. Then since our $\phi$ is strictly decreasing, for $m_i = \mu(\{ \pm e_i \})$, $i = 1,2,3$,
\begin{align*}
     \phi(\infty) \frac{|K|}{3} < m_i <  \phi(0) \frac{|K|}{3}.
\end{align*}
Thus, we must have that $\frac{m_1}{m_3} < \frac{2|K|/3}{|K|/3} = 2$. However, the measure has
\begin{align*}
    \frac{m_1}{m_3} = \frac{\frac 12 - \epsilon}{\frac 15 + \epsilon} > 2
\end{align*}
since our $\epsilon$ is small enough. This contradiction shows that there cannot be an existence result for this measure.

This discrete example can be generalized to any $ n$-dimensional measure, which tells us that any sufficiency theorem must include the condition
\begin{align}
    \frac{V_K^{(\phi)}(\xi_i \cap S^{n-1})}{V_K^{(\phi)}(S^{n-1})} \leq C b_i
\end{align}
for some positive percentage $C<1$. To prevent this box-type counterexample, we see that we must have
\begin{align*}
    \frac{Cb_1}{1-Cb_{n-1}} < \frac{1}{r_\phi}.
\end{align*}
Solving for $C$, we see that for $n\geq 3$, we need 
\begin{align*}
    C \leq C^*:=  \frac{1}{r_\phi b_1 + b_{n-1}} = \frac{1}{r_\phi\frac{1}{1+(n-1)r_\phi} + \frac{n-1}{n-1+r_\phi}} < 1.
\end{align*}
For $n=3$, $\lambda^*(n=3) \approx 0.85$, whereas $C^* \approx 0.95$.
This gap between $C^*$ and the current multiplier $\lambda^*$ will be addressed in an upcoming paper.

\section{Coercivity under classical subspace concentration condition}\label{sec:compact1}

Theorem \ref{thm:in} is only a slight adaptation of the sufficiency theorem in \cite{BLYZ13jams}. We therefore exclude most details of the proof and refer the reader to Section 6 of \cite{BLYZ13jams}.

Recall the definition of $\psi$ from the previous section as an analog to the logarithm:
\begin{align*}
    \psi(t) = \int_1^t \frac{1}{s\phi(s)}ds.
\end{align*}
Then clearly, for all $t$,
\begin{align*}
    \psi(t)\geq \frac{1}{\phi(1)}\log t.
\end{align*}
We assume the same concentration condition as in the logarithmic Minkowski paper ~\cite{BLYZ13jams}:
\begin{align*}
    \frac{\mu(S^{n-1}\cap \xi_i)}{\mu(S^{n-1})} < \frac in.
\end{align*}
Recall also the minimized functional in ~\cite{BLYZ13jams}
\begin{align*}
    \Phi_{log}(h_K) = \int_{\sn} \log h_K \; d\mu.
\end{align*}
Compare this to our functional \eqref{e:functional} for $K$ with fixed volume 1.
\begin{align*}
    \Phi_{weighted}(h_K) &= \int_{\sn} \psi\left(\frac{h_K}{|K|^{1/n}}\right) d\mu = \int_{\sn} \psi(h_K) \; d\mu\\
    &\geq \int_{\sn} \frac{1}{\phi(1)} \log h_K \; d\mu = \frac{1}{\phi(1)}\Phi_{log}(h_K)
\end{align*}
It is already shown in \cite{BLYZ13jams} that any sequence of bodies with diameters increasing to infinity will push the functional $\Phi_{log}$ to infinity, so the minimizing body must have bounded diameter. Thus, we can see that any sequence of bodies with diameters increasing to infinity will also push the functional $\Phi_{weighted}$ to infinity, so the minimizing body of the weighted logarithmic Minkowski functional must also have bounded diameter. 

We defer the remainder of the existence proof to Section \ref{sec:finalthm}, which relies on the Blaschke selection theorem.

\section{Existence of solution to minimization problem}\label{sec:finalthm}

We provide details for extracting the solution of the weighted cone-volume measure equation from a minimizing sequence for the functional described in Section \ref{sec:variational}. Recall that we showed that these sequences are bounded in Sections \ref{sec:compact2} and \ref{sec:compact1} for the condition \eqref{eqn:Rcond} in Theorem \ref{thm:Rsuff} and the condition \eqref{eqn:incond} in Theorem \ref{thm:in}. This is almost exactly the same as the proof of Theorem 6.3 in \cite{BLYZ13jams}, but we copy most of it here for the reader's convenience.

\begin{theorem}\label{t:logmin0strict} 
Suppose $n\geq 2$, and $\mu$
is an even finite Borel probability measure on $S^{n-1}$ that
satisfies either strict subspace concentration inequality \eqref{eqn:Rcond} or \eqref{eqn:incond}. Then
there exists an origin-symmetric convex body $K \in \mathcal K^n_e$
such that
\[
\inf\left\{\int_{\sn} \psi\left(\frac{h_Q}{|Q|^{1/n}}\right) d\mu :  \text{$|Q| = 1$ and  $Q \in
\mathcal K^n_e$} \right\}= \int_{\sn} \psi\left(\frac{h_K}{|K|^{1/n}}\right) d\mu.
\]
\end{theorem}
For the correct scaling of this convex body $K$, we have that 
\begin{align*}
    \mu = V^{(\phi)}_{K}.
\end{align*}

\begin{proof}
Take a minimizing sequence  $Q_k\in{\mathcal K^n_e}$ such that 
\[
\lim_{k\to\infty}\Phi_\mu(Q_k)
=
\inf\{\Phi_\mu(Q) :\, |Q|=1 \text{ and  $Q \in \mathcal K^n_e$}\}.
\]

From this minimizing sequence, we need to construct a sequence of cross-polytopes that bound the minimizing sequence from below. By John's theorem \cite{Joh37}, there exists an ellipsoid $E_k$ centered at the origin such that 
\begin{align*}
    E_k \subset Q_k \subset \sqrt{n} E_k.
\end{align*}
Then we construct a cross-polytope 
\begin{align*}
    C_k = [\pm h_{1,k}\,u_{1,k},\ldots,\pm h_{n,k}\,u_{n,k}]
\end{align*}
where $u_{1,k},\ldots,u_{n,k}\in S^{n-1}$ are the principal directions of $E_k$ ordered by increasing support function. Define $h_{i,k} = h_{E_k}(u_{i,k})$, and index such that for $i=1,...,n$, 
\begin{align*}
    h_{1,k} \leq ... \leq h_{n,k}.
\end{align*}
Since we have $C_k \subset E_k \subset \sqrt n C_k$, we see that we have bounded the minimizing sequence with 
\begin{align}\label{e:CQ_relationship}
    C_k \subset Q_k \subset n C_k. 
\end{align}

Now we prove that 
\begin{align}\label{e:CQ_compare}
    \Phi(Q_k) \geq \Phi(C_k) - \frac{\log(n)}{\phi(\infty)}.
\end{align}
From \eqref{e:CQ_relationship} and $|Q_k| = 1$, we have $h_{C_k}(u) \leq h_{Q_k}(u)$ and $|Q_k| = 1 \leq n^n |C_k|$. Then we have
\begin{align*}
    h_{Q_k}(u) \geq h_{C_k}(u) \geq \frac 1n \frac{h_{C_k}(u)}{|C_k|^{1/n}}.
\end{align*}
Note also since $\phi(s) \geq \phi(\infty)$, 
\begin{align*}
    \psi\left(\frac1n t\right) = \psi(t) - \int_{\frac tn}^t \frac{1}{s\phi(s)}ds \geq \psi(t) - \frac{\log n}{\phi(\infty)}. 
\end{align*}
Since $|Q_k| = 1$ and $\psi$ is increasing, we can conclude that 
\begin{align*}
    \Phi(Q_k) &= \int_{\sn} \psi(h_{Q_k}) d\mu \geq \int_{\sn} \psi\left(\frac1n \frac{h_{C_k}}{|C_k|^{1/n}}\right) d\mu\\
    & \geq  \int_{\sn} \psi\left( \frac{h_{C_k}}{|C_k|^{1/n}}\right) - \frac{\log n}{\phi(\infty)} = \Phi(C_k) - \frac{\log n}{\phi(\infty)}.
\end{align*}

Now suppose for contradiction that the minimizing sequence $\{Q_k\}$ is not bounded, so the sequence of cross-polytopes outside is also unbounded. And for a subsequence, $\lim_{k\to \infty} h_{n,k} = \infty.$ 
We also scale $C_k$ so that $|C_k| = 1$, which still preserves $\Phi_\mu(C_k)$.

Then by Lemma \ref{l:crosslimit2} for the condition in \eqref{eqn:Rcond} or the equivalent Lemma 6.2 from \cite{BLYZ13jams} for \eqref{eqn:incond}, we see that $\{\Phi_\mu (C_k)\} \to \infty$ as $k\to \infty$. Thus, from \eqref{e:CQ_compare}, $\{\Phi_\mu(Q_k)\} \to \infty$ also. But we know that this cannot be the minimizing sequence because the functional is finite for the unit-volume ball 
\begin{align*}
    \Phi_\mu(\omega_n^{-1/n}B) = \int_{\sn} \psi(\omega_n^{-1/n}) d\mu.
\end{align*}
We should have 
\begin{equation}
\lim_{k\to\infty} \Phi_\mu(Q_k) \le \int_{\sn} \psi(\omega_n^{-1/n}) d\mu.
\end{equation}
Thus, we have a contradiction. 

It must be that the minimizing sequence $\{Q_k\}$ is bounded. By the Blaschke selection theorem, $\{Q_k\}$ has a subsequence that converges to an origin-symmetric convex body $\tilde{K}$. Thus, the minimization problem \eqref{e:min-problem} attains its minimum at $\tilde{K}$. Continuity of volume and $\phi$ give $|\tilde{K}| = 1$ and $\Phi_\mu(Q_k) \to \Phi_\mu(\tilde{K})$. And for this minimum $\tilde{K}$, we have from Lemma \ref{l:variational} that there is a rescaling $K = c\tilde{K}$ that solves the desired measure equation \eqref{e:weighted_meas}
\begin{align*}
    \mu = V^{(\phi)}_{K}.
\end{align*}

\end{proof}

\section{Acknowledgments}
This material is based upon work supported by the National Science Foundation Graduate
Research Fellowship under Grant No. DGE-2039655.
The author thanks her advisors Gaoyong Zhang and Deane Yang for introducing the problem and for guiding discussions. The author also thanks Nestor Guillen for helpful advice. No AI tools were used for the research of the paper.

\bibliographystyle{elsarticle-num}
\bibliography{references}

\end{document}